\documentclass[11pt]{amsart}
\usepackage[utf8]{inputenc}
\usepackage[T1]{fontenc}
\usepackage{amsmath,amssymb,amsthm}
\usepackage{booktabs}
\usepackage{tikz}
\usepackage{hyperref}

\newtheorem{theorem}{Theorem}[section]
\newtheorem{proposition}[theorem]{Proposition}
\newtheorem{lemma}[theorem]{Lemma}
\newtheorem{corollary}[theorem]{Corollary}

\theoremstyle{definition}
\newtheorem{definition}[theorem]{Definition}
\newtheorem{example}[theorem]{Example}
\newtheorem{remark}[theorem]{Remark}
\newtheorem{question}[theorem]{Question}

\newcommand{\N}{\mathbb{N}_0}
\newcommand{\G}{\mathrm{G}}
\newcommand{\Ap}{\mathrm{Ap}}
\newcommand{\SG}{\mathrm{SG}}

\title[Beyond quasi-ordinarization]{Beyond quasi-ordinarization: swapping\\ the multiplicity for a large gap}
\author{José Miguel Serradilla-Merinero}
\address{Escuela Superior de Ingeniería y Tecnología (ESIT)\\
	Universidad Internacional de La Rioja (UNIR)\\
	Logroño\\
	Spain}
\email{josemiguel.serradilla@unir.net}  
\subjclass[2020]{Primary 20M14; Secondary 05A16, 11D07}
\keywords{Numerical semigroup, genus, gaps, ordinarization transform,
quasi-ordinarization transform, Ap\'ery set, Kunz coordinates}

\begin{document}

\begin{abstract}
The ordinarization and quasi-ordinarization transforms replace the
multiplicity $m$ of a numerical semigroup $S$ by its largest and its second
largest gap, respectively. We study the transform $T_k(S)=(S\setminus\{m\})\cup\{F_k\}$,
where $F_k$ is the $k$-th largest gap. We characterize when $T_k(S)$ is a
numerical semigroup, both in terms of differences of the largest gaps and in
terms of Kunz coordinates, and we give a complete description for $k=3$.
For $k=3$ and $m\le g-2$, where $g$ is the genus, we prove that if $T_3(S)$
is a numerical semigroup then so is every iterate as long as the multiplicity
is at most $g-2$, and the orbit ends at the
semigroup with gaps $\{1,\dots,g-2\}\cup\{F_2,F\}$. This fails for every
$k\ge 4$. Finally, using results of Kaplan and Ye, we show that for every
$\delta<(5-\sqrt5)/10\approx 0.276$, almost all numerical semigroups $S$ of
genus $g$ satisfy $m\le g-k+1$ and are such that $T_k(S)$ is a numerical
semigroup, simultaneously for all $k\le\delta g$; this bound on $\delta$ is
optimal.
\end{abstract}
\maketitle

\section{Introduction}

Let $S$ be a numerical semigroup with multiplicity $m$, Frobenius number
$F$ and genus $g$, and let $F=F_1>F_2>\cdots>F_g$ be its gaps. The
ordinarization transform $S\mapsto(S\setminus\{m\})\cup\{F\}$ was introduced
by Bras-Amorós~\cite[Section~2.1]{Brasord}, and the quasi-ordinarization
transform $S\mapsto(S\setminus\{m\})\cup\{F_2\}$
in~\cite[Definition~1]{bras-amoros_quasi-ordinarization_2021}. Both preserve
the genus and, on their natural domains, always produce a numerical
semigroup; iterating them organizes the numerical semigroups of a given genus
into a tree and a forest, respectively. They were introduced as tools
towards the conjecture that the number $n_g$ of numerical semigroups of genus
$g$ satisfies $n_{g+1}\ge n_g$~\cite{Brasord}, \cite[Conjecture~2]{Kap17},
which would follow from the Fibonacci-like inequality
$n_g\ge n_{g-1}+n_{g-2}$ conjectured in~\cite{Brasfib} (see
also~\cite[Conjecture~1]{Kap17}). The asymptotic
Fibonacci-like growth of $n_g$ was proved by Zhai~\cite{Zhai2013};
ordinarization numbers have been further studied by Cyrusian and
Kaplan~\cite{Cyr26}; and Eliahou and Fromentin proved the Fibonacci-like
inequalities $n'_{g-1}+n'_{g-2}\le n'_g$, for all $g\ge 3$, for the number
$n'_g$ of semigroups of genus $g$ whose conductor is at most three times the
multiplicity~\cite{ElFr20}. A proof of $n_{g+1}\ge n_g$ has recently been
announced in the preprint~\cite{Liu26}; see~\cite{Kap17} for a survey of
these counting problems. Blanco and
Rosales~\cite{BlRo12} studied the set of numerical semigroups of a given
genus and Frobenius number using the operation
$S\mapsto(S\setminus\{m\})\cup\{F-m\}$, defined when $F>2m$; it
preserves the genus and the Frobenius number, strictly increases the
multiplicity, and organizes these semigroups into a forest whose roots are
the semigroups with $F<2m$~\cite[Lemma~8 and Proposition~9]{BlRo12}. Their
operation overlaps with ours: when $F>2m$ it coincides with $T_2$ if
$F-F_2=m$, and with $T_3$ if $F-F_3=m$ (in which case~\cite[Lemma~8]{BlRo12}
guarantees that $T_3(S)$ is a numerical semigroup, in agreement with
Theorem~\ref{thm:T3}). In fact, if $F>2m$ then $F-m$ is a gap, say $F-m=F_j$,
and their operation is exactly $T_j$; that $T_j(S)$ is then a numerical
semigroup also follows from Theorem~\ref{thm:Tk}, since $2F_j=2F-2m>F$ and
$F_i-F_j\le m$ for $i<j$.

It was observed in~\cite[Remark~1]{bras-amoros_quasi-ordinarization_2021}
that replacing the multiplicity by the \emph{third} largest gap does not, in
general, give a numerical semigroup. For instance, $\{0,2,4,6,8,10,\to\}$
becomes
$\{0,4,5,6,8,10,\to\}$, which does not contain $9=4+5$ (here $\to$ means
that all larger integers belong to the set). In this paper we study the
transform
\[
T_k(S)=(S\setminus\{m\})\cup\{F_k\}
\]
for every $k$. Our main results are the following.

\begin{itemize}
\item \emph{A criterion} (Theorem~\ref{thm:Tk} and
Proposition~\ref{prop:Tkkunz}). $T_k(S)$ is a numerical semigroup if and only
if $2F_k\in S\setminus\{m\}$ and $F_j-F_k\notin S\setminus\{0,m\}$ for all
$j\le k-2$. When $m\le g-k+1$, in Kunz coordinates
(Definition~\ref{def:kunz}), there are only two kinds of obstruction:
$2F_k$ is one of the $k-1$ largest gaps, or two of them are of the form
$F_j$ and $F_j-m$ and, writing $F_j-F_k=qm+r$ with $0\le r<m$, either $r=0$ or
the single Kunz coordinate $\kappa_r$ is at most $q$. For $k=1,2$ this recovers the fact that
the ordinarization and quasi-ordinarization transforms are well defined.
\item \emph{The case $k=3$} (Theorem~\ref{thm:T3}). $T_3(S)$ is a numerical
semigroup if and only if $S$ is not one of five small exceptions,
$2F_3\notin\{F_2,F\}$, and, when $F-F_2=m$, a single explicit condition on
the Ap\'ery set of $S$ with respect to $m$ holds.
\item \emph{Orbits: $k=3$ versus $k\ge 4$} (Theorem~\ref{thm:iteration},
Corollary~\ref{cor:chain} and Proposition~\ref{prop:noiteration}). If
$m\le g-2$ and $T_3(S)$ is a numerical semigroup, then all the iterates of
$T_3$ are numerical semigroups until the multiplicity exceeds $g-2$, and the
orbit ends at $\N\setminus(\{1,\dots,g-2\}\cup\{F_2,F\})$. This gives a forest
structure, indexed by the pair $(F,F_2)$, on the semigroups of genus $g$ for
which $T_3$ is defined. For every $k\ge 4$ the analogous statement is false.
\item \emph{Density} (Theorem~\ref{thm:densityk}). For every
$\delta<(5-\sqrt5)/10\approx 0.276$, the proportion of numerical semigroups
$S$ of genus $g$ that lie in the natural domain $m\le g-k+1$ of $T_k$ and
for which $T_k(S)$ is a numerical semigroup, for all $k\le\delta g$, tends
to $1$, and this bound on $\delta$ is optimal. The
proof combines the criterion above with results of Kaplan and
Ye~\cite{KaYe13}: the two obstructions force $g<(1+\varepsilon)m+k$, which is
rare, since $m/g$ tends to $(5+\sqrt5)/10$ for almost all numerical
semigroups.
\end{itemize}

Section~\ref{sec:prelim} fixes notation. Section~\ref{sec:criterion}
contains the criterion and the cases $k=1,2$, and Section~\ref{sec:T3} the
case $k=3$. Section~\ref{sec:orbits} studies the orbits,
Section~\ref{sec:forest} the forest defined by $T_3$, and
Section~\ref{sec:density} the density results, together with some computed
data. Section~\ref{sec:questions} lists open questions.

\subsection*{Methodology and use of AI tools}
The problem studied here, namely replacing the multiplicity of a numerical
semigroup by its third largest gap as a generalization of the ordinarization
and quasi-ordinarization transforms, and the initial idea of this work are
due to the author. The subsequent development was carried out with the
assistance of the large language models Claude Opus 5.5 and Claude Sonnet 5.5
(Anthropic), accessed through claude.ai in December 2026. These models were
used to help obtain the characterizations of when the transforms yield a
numerical semigroup, to propose and draft proofs, to search and check the
literature, to review the manuscript critically, to draft parts of the text
in English, and to write all the computer programs used to verify the
results. Every statement labelled as a theorem, proposition,
lemma or corollary is proved in the text; in addition, all of them were
checked by exhaustive computation over all numerical semigroups up to the
genus indicated in each case (genus $22$ to $29$), with programs written in
Python, C and GAP (using the package \texttt{numericalsgps}). The code is
available as indicated in the Code availability statement. The author has
checked every proof, every computation reported in the paper and every
reference, and takes full responsibility for the content of this article.

\section{Preliminaries and notation}\label{sec:prelim}

We follow the notation
of~\cite{RoGar09,Brasord,bras-amoros_quasi-ordinarization_2021}; general
background can be found in~\cite{RoGar09,AsGa16}. A
numerical semigroup is a submonoid $S$ of $(\N,+)$ with finite complement.
We write $m=m(S)=\min(S\setminus\{0\})$ for its multiplicity,
$\G(S)=\N\setminus S$ for its set of gaps, $g=g(S)=\#\G(S)$ for its genus,
and $F=F(S)=\max\G(S)$ for its Frobenius number.

Our main computational tool is the Ap\'ery set with respect to the
multiplicity, written in Kunz coordinates.

\begin{definition}\label{def:kunz}
Let $S$ be a numerical semigroup and $n\in S\setminus\{0\}$. The
\emph{Ap\'ery set} of $S$ with respect to $n$ is
$\Ap(S,n)=\{s\in S:s-n\notin S\}=\{w_0,w_1,\dots,w_{n-1}\}$, where $w_i$ is
the least element of $S$ congruent to $i$ modulo $n$
\cite[Lemma~2.4]{RoGar09}. For $n=m$ and $1\le r\le m-1$ we write
\[
w_r=\kappa_r m+r ,
\]
and call $(\kappa_1,\dots,\kappa_{m-1})$ the \emph{Kunz coordinates} of
$S$~\cite{Kunz87,RGGB02}.
\end{definition}

The following facts are elementary and are used throughout.
\begin{enumerate}
\item An integer $x\ge 0$ belongs to $S$ if and only if
$x\ge w_{x\bmod n}$. Indeed, if $x\in S$ then $x\ge w_{x\bmod n}$ by the
minimality of $w_{x\bmod n}$; conversely, if $x\ge w_{x\bmod n}$ then
$x=w_{x\bmod n}+tn$ with $t\ge 0$, and $x\in S$ because $w_{x\bmod n}$ and
$n$ are in $S$.
\item In particular, for $n=m$, an integer $x\equiv r\pmod m$ with $r\ne 0$
belongs to $S$ if and only if $x\ge\kappa_r m+r$. The gaps congruent to $r$
are $r,r+m,\dots,r+(\kappa_r-1)m$, so $\kappa_r\ge 1$ (as $0<r<m$ is a
gap), $g=\kappa_1+\dots+\kappa_{m-1}$, and $F=\max_r(\kappa_r m+r)-m$
(cf.~\cite[Proposition~2.12]{RoGar09}).
\item A vector $(\kappa_1,\dots,\kappa_{m-1})$ of positive integers is the
vector of Kunz coordinates of a numerical semigroup of multiplicity $m$ if
and only if $\kappa_i+\kappa_j\ge\kappa_{i+j}$ for $i+j<m$ and
$\kappa_i+\kappa_j+1\ge\kappa_{i+j-m}$ for $i+j>m$~\cite{Kunz87,RGGB02}.
We do not use this description in the proofs, but it explains why
conditions on a single coordinate, such as those in
Proposition~\ref{prop:Tkkunz} and Theorem~\ref{thm:T3}, are natural.
\end{enumerate}

A numerical semigroup is \emph{ordinary} if $\G(S)=\{1,\dots,g\}$
(equivalently $m=g+1$), and \emph{quasi-ordinary} if $m=g$ (equivalently,
$S$ has exactly one gap larger than $m$).

\begin{definition}
Let $S$ be a numerical semigroup of genus $g$. We write the gaps of $S$ in
decreasing order,
\[
F=F_1>F_2>\cdots>F_g ,
\]
and call $F_k=F_k(S)$ the \emph{$k$-th largest gap} of $S$. Thus $F_2$ is
the sub-Frobenius number of~\cite{bras-amoros_quasi-ordinarization_2021}.
For $1\le k\le g$ we define
\[
T_k(S)=\bigl(S\setminus\{m\}\bigr)\cup\{F_k\},
\qquad
A_k=A_k(S)=\{F_1,\dots,F_{k-1}\}.
\]
\end{definition}

So $T_1$ is the ordinarization transform and $T_2$ is the
quasi-ordinarization transform, and $A_k$ is the set of gaps larger than
$F_k$. The set $T_k(S)$ contains $0$, has finite complement and
$\#\bigl(\N\setminus T_k(S)\bigr)=g$, since $F_k\notin S$ and $m\in S$; the
point is whether it is closed under addition.

We recall the following standard notions~\cite{RoGar09}. An integer
$x\in\G(S)$ is a \emph{pseudo-Frobenius number} of $S$ if $x+s\in S$ for all
$s\in S\setminus\{0\}$, and a \emph{special gap} if, in addition, $2x\in S$.
We write $\SG(S)$ for the set of special gaps.
By~\cite[Proposition~4.33]{RoGar09}, for $x\in\G(S)$ the set $S\cup\{x\}$ is
a numerical semigroup if and only if $x\in\SG(S)$ (see also~\cite{MoRo22},
where algorithms are given to compute all numerical semigroups having a
prescribed special gap).

\begin{lemma}\label{lem:basic}
Let $S$ be a numerical semigroup with multiplicity $m$ and genus $g$.
\begin{enumerate}
\item $S\setminus\{m\}$ is a numerical semigroup.
\item If $x\in\G(S)$ and $x>m$, then $x-m\in\G(S)$.
\item For every $1\le j<g$ we have $F_j-F_{j+1}\le m$.
\item For every $1\le k\le g$ we have $F_k\ge g-k+1$, with equality only if
$m>g-k+1$. In particular, if $m\le g-k+1$ then $F_k>g-k+1\ge m$.
\end{enumerate}
\end{lemma}

\begin{proof}
(1) Any sum of two nonzero elements of $S$ is at least $2m>m$, so $m$ is
never such a sum and $S\setminus\{m\}$ is closed under addition (more
generally, $S\setminus\{x\}$ is a numerical semigroup exactly when $x$ is a
minimal generator of $S$~\cite[Exercise~2.1]{RoGar09}).
(2) If $x-m\in S$ then $x=(x-m)+m\in S$.
(3) If $F_j\le m$ then $F_j-F_{j+1}<F_j\le m$. If $F_j>m$, then by (2)
$F_j-m$ is a gap smaller than $F_j$, hence $F_j-m\le F_{j+1}$.
(4) There are exactly $g-k$ gaps smaller than $F_k$, so $F_k\ge g-k+1$, with
equality only if $\{1,\dots,g-k+1\}\subseteq\G(S)$, which gives
$m>g-k+1$.
\end{proof}

It is therefore natural to apply $T_k$ only when $m\le g-k+1$, that is, when
$S$ has at least $k$ gaps larger than $m$ (recall
$\{1,\dots,m-1\}\subseteq\G(S)$). We call this the \emph{natural domain} of
$T_k$. For $k=1,2$ it consists of the non-ordinary and of the non-ordinary,
non-quasi-ordinary semigroups, respectively, which are the domains used
in~\cite{Brasord,bras-amoros_quasi-ordinarization_2021}.

\section{A criterion for \texorpdfstring{$T_k(S)$}{T\_k(S)}}\label{sec:criterion}

\begin{proposition}\label{prop:general}
Let $S$ be a numerical semigroup with multiplicity $m$, let $x\in\G(S)$ and
$U=(S\setminus\{m\})\cup\{x\}$. Then $U$ is a numerical semigroup if and
only if
\begin{enumerate}
\item[(a)] $2x\in S\setminus\{m\}$, and
\item[(b)] $x+s\in S\setminus\{m\}$ for every $s\in S\setminus\{0,m\}$.
\end{enumerate}
In other words, $U$ is a numerical semigroup if and only if
$x\in\SG(S\setminus\{m\})$.
\end{proposition}

\begin{proof}
By Lemma~\ref{lem:basic}(1), $T=S\setminus\{m\}$ is closed under addition,
so $U=T\cup\{x\}$ is closed under addition if and only if $2x\in U$ and
$x+s\in U$ for all $s\in T\setminus\{0\}$. Since $2x>x$ and $x+s>x$, these
elements lie in $U$ if and only if they lie in $T$.
\end{proof}

\begin{theorem}\label{thm:Tk}
Let $S$ be a numerical semigroup with multiplicity $m$ and genus $g$, and
let $1\le k\le g$. Then $T_k(S)$ is a numerical semigroup if and only if
\begin{enumerate}
\item $2F_k\in S\setminus\{m\}$, and
\item $F_j-F_k\in\G(S)\cup\{m\}$ for every $1\le j\le k-2$.
\end{enumerate}
\end{theorem}

\begin{proof}
We apply Proposition~\ref{prop:general} with $x=F_k$; condition (a) is (1).
Let $s\in S\setminus\{0,m\}$. The integers larger than $F_k$ that are not in
$S\setminus\{m\}$ are $F_1,\dots,F_{k-1}$ and, if $m>F_k$, also $m$.
The case $F_k+s=m$ cannot occur: it would give $0<s=m-F_k<m$, so $s\notin S$.
Hence condition (b) fails exactly when $F_k+s=F_j$ for some $j<k$, that is,
when $F_j-F_k\in S\setminus\{0,m\}$ for some $j<k$. Therefore (b) is
equivalent to $F_j-F_k\in\G(S)\cup\{m\}$ for all $j<k$ (note
$F_j-F_k>0$). Finally, for $j=k-1$ this holds automatically: by
Lemma~\ref{lem:basic}(3), $0<F_{k-1}-F_k\le m$, and every positive integer
smaller than $m$ is a gap.
\end{proof}

On the natural domain, the criterion takes the following form in Kunz
coordinates.

\begin{proposition}\label{prop:Tkkunz}
Let $S$ be a numerical semigroup of genus $g$ and multiplicity $m$, and let
$1\le k\le g-m+1$. Then $T_k(S)$ is a numerical semigroup if and only if
\begin{enumerate}
\item $2F_k\notin A_k$, and
\item for every $j<k$ such that $F_j-m\in A_k$, writing
$F_j-F_k=qm+r$ with $0\le r<m$, we have $r\neq 0$ and $\kappa_r>q$.
\end{enumerate}
In particular, if no two elements of $A_k$ differ by $m$, then $T_k(S)$ is
a numerical semigroup if and only if $2F_k\notin A_k$.
\end{proposition}

\begin{proof}
We use Theorem~\ref{thm:Tk}. By Lemma~\ref{lem:basic}(4), $F_k>m$, so
$2F_k>2m>m$, and the gaps of $S$ larger than $F_k$ are exactly the elements
of $A_k$; so condition (1) of Theorem~\ref{thm:Tk} is equivalent to
$2F_k\notin A_k$.

For condition (2) of Theorem~\ref{thm:Tk} (which we may require for all
$j<k$, since it is automatic for $j=k-1$), let $j<k$ and $d=F_j-F_k>0$.
If $d\le m$, then $d\in\G(S)\cup\{m\}$. If $d>m$, then $F_j>m$, so
$F_j-m$ is a gap by Lemma~\ref{lem:basic}(2), and it is larger than $F_k$;
hence $F_j-m\in A_k$. Conversely, if $F_j-m\in A_k$ then $F_j-m>F_k$, that
is, $d>m$. Therefore condition (2) of Theorem~\ref{thm:Tk} says exactly that
$d\notin S$ for every $j<k$ with $F_j-m\in A_k$. Write $d=qm+r$ with
$0\le r<m$; note $q\ge 1$. If $r=0$ then $d\in S$. If $r\neq 0$, then
$d\notin S$ if and only if $d<\kappa_r m+r$, that is, $q<\kappa_r$.
The last assertion follows because then no $j$ satisfies $F_j-m\in A_k$.
\end{proof}

Thus, for every $k$, there are two kinds of obstruction: (A) $2F_k$ is one
of the $k-1$ largest gaps, and (B) two of the $k-1$ largest gaps differ by
$m$ and, for the corresponding difference $F_j-F_k=qm+r$, either $r=0$ or
the single Kunz coordinate $\kappa_r$ is at most $q$.

\subsection*{The cases \texorpdfstring{$k=1$ and $k=2$}{k=1 and k=2}}

For $k=1$ condition (2) of Theorem~\ref{thm:Tk} is empty, and $2F\in S$
because $2F>F$. Moreover $2F=m$ forces $m>F$, so $S$ is ordinary with
$m=F+1$, whence $F=1$ and $S=\langle 2,3\rangle$. Thus $T_1(S)$ is a
numerical semigroup for every $S\neq\langle 2,3\rangle$; on its natural
domain (non-ordinary $S$) this recovers the ordinarization transform
of~\cite{Brasord}, which is defined to be the identity on ordinary
semigroups.

\begin{corollary}\label{cor:T2}
Let $S$ be a numerical semigroup of genus $g\ge 2$. Then $T_2(S)$ is a
numerical semigroup if and only if $2F_2\neq F$ and $2F_2\neq m$.
In particular, if $S$ is neither ordinary nor quasi-ordinary, then $T_2(S)$
is a numerical semigroup.
\end{corollary}

\begin{proof}
Condition (2) of Theorem~\ref{thm:Tk} is empty. Since $2F_2>F_2$ and the
only gap of $S$ larger than $F_2$ is $F$, we have $2F_2\in S$ if and only
if $2F_2\neq F$. For the last assertion, if $S$ is neither ordinary nor
quasi-ordinary then $m\le g-1$, so $F_2>m$ by Lemma~\ref{lem:basic}(4) and
$2F_2\neq m$. If $2F_2=F$, then every $s\in S$ with $0<s<F_2$ would give
$F-s\in(F_2,F)\subseteq S$ and so $F\in S$; hence
$\{1,\dots,F_2\}\subseteq\G(S)$ and $\G(S)=\{1,\dots,F_2,2F_2\}$, so
$m=F_2+1=g$ and $S$ is quasi-ordinary.
\end{proof}

This recovers~\cite[Lemma~1]{bras-amoros_quasi-ordinarization_2021}, whose
proof uses the inequality $F-F_2<m$; in fact only $F-F_2\le m$ holds
(Lemma~\ref{lem:basic}(3)), with equality for instance for
$\langle 3,5\rangle$, but the conclusion is unaffected since
$m\notin T_2(S)$.

\begin{remark}\label{rem:T2exceptions}
Corollary~\ref{cor:T2} also shows that $T_2(S)$ fails to be a numerical
semigroup only in very few cases. If $2F_2=m$, then $F_2<m$, so $S$ has at
most one gap larger than $m$ and $\{1,\dots,m-1\}\subseteq \G(S)$; one gets
$S=\langle 4,5,6,7\rangle$ or $S=\langle 2,5\rangle$. If $2F_2=F$, the proof
above gives $\G(S)=\{1,\dots,g-1,2g-2\}$. Hence, for each genus
$g\ge 4$ there is exactly one numerical semigroup $S$ of genus $g$ for which
$T_2(S)$ is not a numerical semigroup.
\end{remark}

\section{The third largest gap}\label{sec:T3}

In this section $S$ has genus $g\ge 3$, and we write
\[
a=F_2-F_3,\qquad b=F-F_3 .
\]
By Theorem~\ref{thm:Tk} with $k=3$, $T_3(S)$ is a numerical semigroup if and
only if $2F_3\in S\setminus\{m\}$ and $b\in\G(S)\cup\{m\}$. (The condition on
$a$ that one might expect is automatic, by Lemma~\ref{lem:basic}(3).)
We now make both conditions explicit, without assuming that $S$ lies in the
natural domain.

\begin{lemma}\label{lem:2F3}
Let $S$ be a numerical semigroup of genus $g\ge 3$. Then
$2F_3\in S\setminus\{m\}$ if and only if $2F_3\notin\{F_2,F\}$ and
$S\notin\mathcal{E}$, where
\[
\mathcal{E}=\bigl\{\langle 2,7\rangle,\ \langle 4,5,6\rangle,\
\langle 4,5,7\rangle,\ \langle 4,6,7,9\rangle,\ \langle 6,7,8,9,10,11\rangle\bigr\}.
\]
\end{lemma}

\begin{proof}
Since $2F_3>F_3$ and the only gaps larger than $F_3$ are $F_2$ and $F$, we
have $2F_3\in S$ if and only if $2F_3\notin\{F_2,F\}$. It remains to
determine when $2F_3=m$. In that case $F_3<m$, so $S$ has
$h:=g-(m-1)\le 2$ gaps larger than $m$, and all of $1,\dots,m-1$ are gaps.
Then $F_3$ is the $(3-h)$-th largest element of $\{1,\dots,m-1\}$, that is,
$F_3=m-3+h$, and $2F_3=m$ means $m=6-2h$.
\begin{itemize}
\item $h=0$, $m=6$: $S$ is ordinary, $S=\langle 6,\dots,11\rangle$.
\item $h=1$, $m=4$: $\G(S)=\{1,2,3,F\}$ with $F\in\{5,6,7\}$ ($F<2m$ by
Lemma~\ref{lem:basic}(2)), giving $\langle 4,6,7,9\rangle$,
$\langle 4,5,7\rangle$, $\langle 4,5,6\rangle$.
\item $h=2$, $m=2$: $g=3$ and $S=\langle 2,7\rangle$.
\end{itemize}
In all five cases a direct computation shows that $2F_3=m$.
\end{proof}

For the elements of $\mathcal{E}$ the condition $2F_3\notin\{F_2,F\}$
holds, so the exceptional set cannot be absorbed into it. All elements of
$\mathcal{E}$ satisfy $m\ge g-1$, so they lie outside the natural domain of
$T_3$.

\begin{lemma}\label{lem:b}
Let $S$ be a numerical semigroup of genus $g\ge 3$.
\begin{enumerate}
\item If $F-F_2\neq m$, then $b\le m$, and so $b\in\G(S)\cup\{m\}$.
\item If $F-F_2=m$, then $b=a+m$, and $b\in\G(S)\cup\{m\}$ if and only if
$a<m$ and $w_a\ge a+2m$, where $w_a\in\Ap(S,m)$.
\end{enumerate}
\end{lemma}

\begin{proof}
(1) Suppose $b>m$. Then $F-m>F_3$, and $F-m$ is a gap by
Lemma~\ref{lem:basic}(2). The only gap in $(F_3,F)$ is $F_2$, so
$F-m=F_2$. Hence $F-F_2\neq m$ implies $b\le m$, and then $b$ is either a
positive integer smaller than $m$, hence a gap, or $b=m$.

(2) Now $b=(F_2-F_3)+(F-F_2)=a+m>m$, so $b\in\G(S)\cup\{m\}$ if and only if
$b\notin S$. By Lemma~\ref{lem:basic}(3), $a\le m$. If $a=m$ then $b=2m\in S$.
If $a<m$, then $a$ is a gap, so $w_a>a$, and $b=a+m\notin S$ if and only
if $a+m<w_a$; since $w_a\equiv a\pmod m$, this means $w_a\ge a+2m$.
\end{proof}

\begin{theorem}\label{thm:T3}
Let $S$ be a numerical semigroup of genus $g\ge 3$, with multiplicity $m$,
Frobenius number $F=F_1$, and second and third largest gaps $F_2$ and $F_3$.
Let $\Ap(S,m)=\{w_0,\dots,w_{m-1}\}$. Then $T_3(S)$ is a numerical
semigroup if and only if $S\notin\mathcal{E}$ and
\begin{enumerate}
\item $2F_3\notin\{F_2,F\}$, and
\item if $F-F_2=m$, then $F_2-F_3<m$ and $w_{F_2-F_3}\ge F_2-F_3+2m$.
\end{enumerate}
Equivalently, $T_3(S)$ is a numerical semigroup if and only if
$2F_3\in S\setminus\{m\}$ and $F-F_3\notin S\setminus\{m\}$.
\end{theorem}

\begin{proof}
Combine Theorem~\ref{thm:Tk} with Lemmas~\ref{lem:2F3} and~\ref{lem:b}.
\end{proof}

Condition (2) says that the Kunz coordinate $\kappa_{F_2-F_3}$ is at least
$2$; it only matters when the two largest gaps differ by exactly $m$.

\begin{corollary}\label{cor:F2m}
Let $S$ be a numerical semigroup of genus $g$ with $m\le g-2$. If
$F<2F_3$ and $F-F_2\ne m$, then $T_3(S)$ is a numerical semigroup.
In particular this holds whenever $m\le g-2$ and $F<2m$.
\end{corollary}

\begin{proof}
Since $m\le g-2$ we have $S\notin\mathcal{E}$. Condition (1) of
Theorem~\ref{thm:T3} holds because $2F_3>F>F_2$, and condition (2) is
vacuous. If $F<2m$, then $F_3>m>F/2$ by Lemma~\ref{lem:basic}(4), and
$F-F_2<F-m<m$.
\end{proof}

\begin{corollary}\label{cor:sufficient}
If $F_3>\max\{F-m,\,F/2\}$ and $S\neq\langle 6,\dots,11\rangle$, then $T_3(S)$
is a numerical semigroup.
\end{corollary}

\begin{proof}
$F_3>F/2$ gives $2F_3>F$, so (1) holds; $F_3>F-m$ gives
$F-F_2<F-F_3<m$, so (2) is vacuous. Finally, $2F_3>F$ excludes from
$\mathcal{E}$ every element except $\langle 6,\dots,11\rangle$
(for which $F=5$, $F_3=3$).
\end{proof}

\subsection*{Examples}

\begin{example}[Ordinary semigroups]
Let $S=\langle m,m+1,\dots,2m-1\rangle$ with $m\ge 4$. Then $F=m-1$,
$F_2=m-2$, $F_3=m-3$, and $F-F_2=1\neq m$. Hence $T_3(S)$ is a numerical
semigroup if and only if $2(m-3)\in S\setminus\{m\}$, that is, if and only
if $m\ge 7$. For $m=7$ we get $T_3(S)=\{0,4,8,\to\}=\langle 4,9,10,11\rangle$,
whose multiplicity is smaller than that of $S$ (here $m>g-2$, outside the
natural domain).
\end{example}

\begin{example}
Let $S=\langle 5,7,8\rangle$, with $\G(S)=\{1,2,3,4,6,9,11\}$, so $g=7$ and
$m=5\le g-2$. Here $F=11$, $F_2=9$, $F_3=6$, $F-F_2=2\neq m$ and
$2F_3=12\notin\{9,11\}$. Hence
$T_3(S)=\{0,6,7,8,10,12,\to\}=\langle 6,7,8,10\rangle$ is a numerical
semigroup, of genus $7$ and Frobenius number $11$.
\end{example}

\begin{figure}[ht]
\centering
\begin{tikzpicture}[elt/.style={circle,draw,inner sep=0pt,minimum size=5pt}]
\node[font=\scriptsize] at (0.00,0.55) {0};
\node[font=\scriptsize] at (0.62,0.55) {1};
\node[font=\scriptsize] at (1.24,0.55) {2};
\node[font=\scriptsize] at (1.86,0.55) {3};
\node[font=\scriptsize] at (2.48,0.55) {4};
\node[font=\scriptsize] at (3.10,0.55) {5};
\node[font=\scriptsize] at (3.72,0.55) {6};
\node[font=\scriptsize] at (4.34,0.55) {7};
\node[font=\scriptsize] at (4.96,0.55) {8};
\node[font=\scriptsize] at (5.58,0.55) {9};
\node[font=\scriptsize] at (6.20,0.55) {10};
\node[font=\scriptsize] at (6.82,0.55) {11};
\node[font=\scriptsize] at (7.44,0.55) {12};
\node[anchor=east] at (-0.5,0) {$S=\langle 4,9,10,15\rangle$};
\node[elt,fill=black] at (0.00,0) {};
\node[elt,draw=black,fill=white] at (0.62,0) {};
\node[elt,draw=black,fill=white] at (1.24,0) {};
\node[elt,draw=black,fill=white] at (1.86,0) {};
\node[elt,fill=black] at (2.48,0) {};
\node[elt,draw=black,fill=white] at (3.10,0) {};
\node[elt,draw=black,fill=white] at (3.72,0) {};
\node[elt,draw=black,fill=white] at (4.34,0) {};
\node[elt,fill=black] at (4.96,0) {};
\node[elt,fill=black] at (5.58,0) {};
\node[elt,fill=black] at (6.20,0) {};
\node[elt,draw=black,fill=white] at (6.82,0) {};
\node[elt,fill=black] at (7.44,0) {};
\node[anchor=west] at (7.77,0) {$\cdots$};
\node[anchor=east] at (-0.5,-0.6) {$T_3(S)$};
\node[elt,fill=black] at (0.00,-0.6) {};
\node[elt,draw=black,fill=white] at (0.62,-0.6) {};
\node[elt,draw=black,fill=white] at (1.24,-0.6) {};
\node[elt,draw=black,fill=white] at (1.86,-0.6) {};
\node[elt,draw=black,fill=white,dashed] at (2.48,-0.6) {};
\node[elt,draw=black,fill=white] at (3.10,-0.6) {};
\node[elt,fill=black,draw=black,double,double distance=1.2pt] at (3.72,-0.6) {};
\node[elt,draw=black,fill=white] at (4.34,-0.6) {};
\node[elt,fill=black] at (4.96,-0.6) {};
\node[elt,fill=black] at (5.58,-0.6) {};
\node[elt,fill=black] at (6.20,-0.6) {};
\node[elt,draw=black,fill=white] at (6.82,-0.6) {};
\node[elt,fill=black] at (7.44,-0.6) {};
\node[anchor=west] at (7.77,-0.6) {$\cdots$};
\node[anchor=east] at (-0.5,-1.4) {$S'=\langle 4,5\rangle$};
\node[elt,fill=black] at (0.00,-1.4) {};
\node[elt,draw=black,fill=white] at (0.62,-1.4) {};
\node[elt,draw=black,fill=white] at (1.24,-1.4) {};
\node[elt,draw=black,fill=white] at (1.86,-1.4) {};
\node[elt,fill=black] at (2.48,-1.4) {};
\node[elt,fill=black] at (3.10,-1.4) {};
\node[elt,draw=black,fill=white] at (3.72,-1.4) {};
\node[elt,draw=black,fill=white] at (4.34,-1.4) {};
\node[elt,fill=black] at (4.96,-1.4) {};
\node[elt,fill=black] at (5.58,-1.4) {};
\node[elt,fill=black] at (6.20,-1.4) {};
\node[elt,draw=black,fill=white] at (6.82,-1.4) {};
\node[elt,fill=black] at (7.44,-1.4) {};
\node[anchor=west] at (7.77,-1.4) {$\cdots$};
\node[anchor=east] at (-0.5,-2.0) {$T_3(S')$};
\node[elt,fill=black] at (0.00,-2.0) {};
\node[elt,draw=black,fill=white] at (0.62,-2.0) {};
\node[elt,draw=black,fill=white] at (1.24,-2.0) {};
\node[elt,draw=black,fill=white] at (1.86,-2.0) {};
\node[elt,draw=black,fill=white,dashed] at (2.48,-2.0) {};
\node[elt,fill=black] at (3.10,-2.0) {};
\node[elt,fill=black,draw=black,double,double distance=1.2pt] at (3.72,-2.0) {};
\node[elt,draw=black,fill=white] at (4.34,-2.0) {};
\node[elt,fill=black] at (4.96,-2.0) {};
\node[elt,fill=black] at (5.58,-2.0) {};
\node[elt,fill=black] at (6.20,-2.0) {};
\node[elt,draw=black,fill=white] at (6.82,-2.0) {};
\node[elt,fill=black] at (7.44,-2.0) {};
\node[anchor=west] at (7.77,-2.0) {$\cdots$};
\draw[thick] (11*0.62-0.12,-2.12) -- (11*0.62+0.12,-1.88);
\draw[thick] (11*0.62-0.12,-1.88) -- (11*0.62+0.12,-2.12);
\node[font=\scriptsize,anchor=north] at (11*0.62,-2.15) {$5+6$};
\end{tikzpicture}
\caption{The transform $T_3$ on the two semigroups of
Example~\ref{ex:wcond}, shown on $\{0,\dots,12\}$ (all larger integers
belong to every set). Black dots are elements and white dots are gaps; the
multiplicity $4$ is removed (dashed) and the third largest gap $F_3=6$ is
added (double circle). Both semigroups have $F=11$, $F_2=7$, $F_3=6$ and
$F-F_2=m$. For $S$ the result is a numerical semigroup; for $S'$ it is not,
since $5+6=11$ is the Frobenius number, in accordance with condition (2) of
Theorem~\ref{thm:T3} ($w_1=9$ for $S$ but $w_1=5$ for $S'$).}
\label{fig:T3example}
\end{figure}
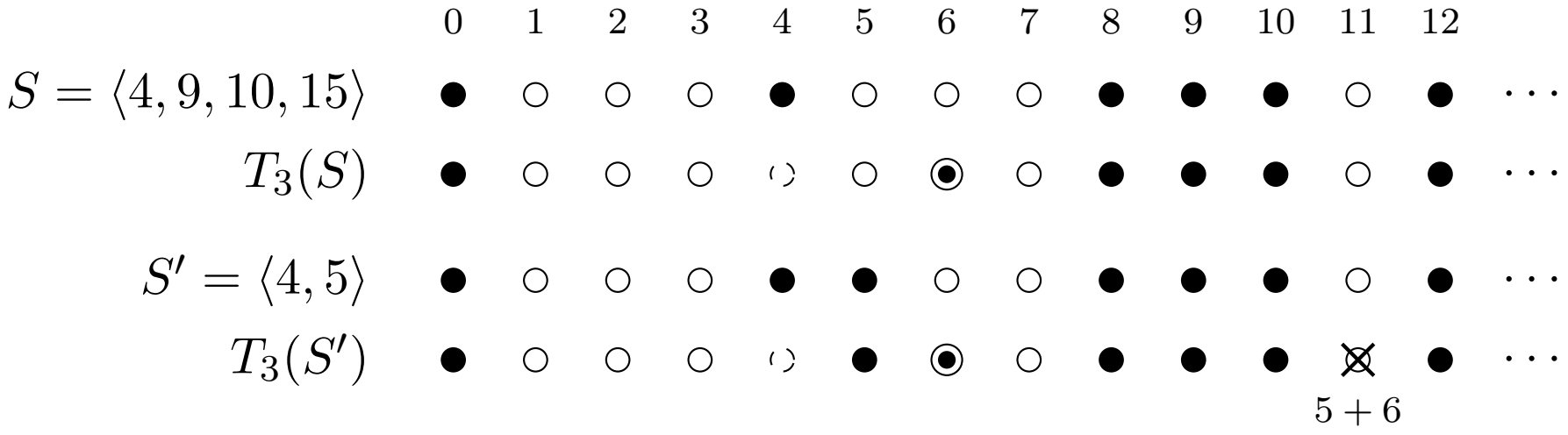

\begin{example}\label{ex:wcond}
Let $S=\langle 4,9,10,15\rangle$, with $\G(S)=\{1,2,3,5,6,7,11\}$, so $g=7$
and $m=4$. Now $F=11$, $F_2=7$, $F_3=6$ and $F-F_2=4=m$, so condition (2) of
Theorem~\ref{thm:T3} applies: $a=F_2-F_3=1<m$ and $w_1=9\ge 1+2m$. Hence
$T_3(S)=\{0,6,8,9,10,12,\to\}$ is a numerical semigroup.
By contrast, $S=\langle 4,5\rangle$ (of genus $6$), with
$\G(S)=\{1,2,3,6,7,11\}$, has the same $F$, $F_2$, $F_3$ and $m$, but
$w_1=5<1+2m$; indeed $6+5=11\notin T_3(S)$. See
Figure~\ref{fig:T3example}.
\end{example}

\begin{example}\label{ex:failB}
For $S=\langle 2,2\ell+1\rangle$ with $\ell\ge 4$ we have $F=2\ell-1$,
$F_2=2\ell-3$, $F_3=2\ell-5$, so $F-F_2=2=m$, $a=2=m$ and $b=4\in S$: $T_3(S)$ is not a
numerical semigroup. This is the example of the introduction for $\ell=5$.
\end{example}

\section{Orbits}\label{sec:orbits}

\begin{proposition}\label{prop:invariants}
Let $S$ be a numerical semigroup of genus $g$ with $m\le g-k+1$, and assume
that $S'=T_k(S)$ is a numerical semigroup. Then:
\begin{enumerate}
\item $g(S')=g$;
\item $m(S')=\min\{F_k,\ \min(S\setminus\{0,m\})\}>m$;
\item $\#\{s\in S': 0<s\le g-k+1\}=\#\{s\in S: 0<s\le g-k+1\}-1$;
\item if $k\ge 2$, then $F(S')=F(S)$.
\end{enumerate}
\end{proposition}

\begin{proof}
(1) was observed in Section~\ref{sec:prelim}. (2) The nonzero elements of
$S'$ are $F_k$ and those of $S\setminus\{0,m\}$; the latter are larger than
$m$, and $F_k>m$ by Lemma~\ref{lem:basic}(4). (3) $T_k$ removes $m\le g-k+1$
and adds $F_k>g-k+1$ (Lemma~\ref{lem:basic}(4)). (4) If $k\ge 2$ then
$F\notin S'$, and every integer larger than $F$ lies in $S\setminus\{m\}$
because $m<F$.
\end{proof}

Part (3) unifies two known descriptions: the ordinarization number of $S$
is the number of nonzero elements of $S$ that are at most $g$
\cite[Lemma~1]{Brasord}, and its quasi-ordinarization number is the number
of those that are at most $g-1$
\cite[Lemma~3]{bras-amoros_quasi-ordinarization_2021}.

\subsection{The case \texorpdfstring{$k=3$}{k=3}}

Throughout this subsection $S$ has genus $g$ and $m\le g-2$, so that
$F_3>g-2\ge m$ by Lemma~\ref{lem:basic}(4). Write $S'=T_3(S)$ and
$m'=m(S')$ when $S'$ is a numerical semigroup. Since
$\G(S')=(\G(S)\setminus\{F_3\})\cup\{m\}$ and $m<F_3<F_2$, the two largest
gaps of $S'$ are again $F$ and $F_2$. Thus $T_3$ preserves the genus, the
Frobenius number and the second largest gap.

\begin{lemma}\label{lem:noB}
If $m\le g-2$ and $S'=T_3(S)$ is a numerical semigroup, then
$F-F_2\neq m'$.
\end{lemma}

\begin{proof}
By Proposition~\ref{prop:invariants}(2), $m'>m$. Since $F>m$, the integer
$F-m$ is a gap of $S$ by Lemma~\ref{lem:basic}(2). If $F-F_2=m'$, then
$F_2=F-m'<F-m<F$, so $F-m$ would be a gap of $S$ strictly between $F_2$
and $F$, which is impossible.
\end{proof}

\begin{theorem}\label{thm:iteration}
Let $S$ be a numerical semigroup of genus $g$ with $m\le g-2$ such that
$S'=T_3(S)$ is a numerical semigroup. If $m'\le g-2$, then $T_3(S')$ is also
a numerical semigroup.
\end{theorem}

\begin{proof}
Since $m'\le g-2$, Lemma~\ref{lem:basic}(4) applied to $S'$ gives
$F_3(S')>g-2\ge m$; as $\G(S')=(\G(S)\setminus\{F_3\})\cup\{m\}$, this
means $F_3(S')=F_4$, the fourth largest gap of $S$. Also $S'\notin\mathcal{E}$,
because every element of $\mathcal{E}$ has multiplicity at least its genus
minus one. We check the conditions of Theorem~\ref{thm:T3} for $S'$, whose
three largest gaps are $F>F_2>F_4$.

Condition (2) is vacuous by Lemma~\ref{lem:noB}.

For condition (1), suppose that $2F_4\in\{F_2,F\}$; then $2F_4\le F$. The gaps
of $S'$ in $(F/2,F]$ are then among $F_2$ and $F$. If $s\in S'$ and
$0<s<F/2$, then $F-s$ is a gap of $S'$ (otherwise $F\in S'$) lying in
$(F/2,F)$, so $F-s=F_2$. Hence $S'\cap(0,F/2)\subseteq\{F-F_2\}$. But
$m'\le g-2<F_4\le F/2$, so $m'=F-F_2$, contradicting
Lemma~\ref{lem:noB}.
\end{proof}

For integers $g\ge 3$ and $F>F_2>g-2$ we write
\[
O_{g,F,F_2}=\N\setminus\bigl(\{1,\dots,g-2\}\cup\{F_2,F\}\bigr).
\]

\begin{corollary}\label{cor:chain}
Let $S$ be a numerical semigroup of genus $g$ with $m\le g-2$, second
largest gap $F_2$ and Frobenius number $F$, and let
$r=\#\{s\in S:0<s\le g-2\}\ge 1$. If $T_3(S)$ is a numerical semigroup, then
$T_3^{t}(S)$ is a numerical semigroup with multiplicity at most $g-2$ for
$0\le t<r$, and
\[
T_3^{r}(S)=O_{g,F,F_2}.
\]
In particular $F_2\ge g$, and $O_{g,F,F_2}$ is a numerical semigroup of
multiplicity $g-1$.
\end{corollary}

\begin{proof}
By Proposition~\ref{prop:invariants}(3), each application of $T_3$ (as long
as the multiplicity is at most $g-2$) decreases by one the number of nonzero
elements that are at most $g-2$; the multiplicity is at most $g-2$ exactly
while this number is positive. Theorem~\ref{thm:iteration} and induction
show that $T_3^t(S)$ is a numerical semigroup for $1\le t\le r$. The
semigroup $T_3^r(S)$ has genus $g$, its two largest gaps are $F$ and $F_2$,
and it has no nonzero element in $[1,g-2]$; these $g$ gaps are therefore all
its gaps. Finally, $F_3\ge g-1$ by Lemma~\ref{lem:basic}(4), so $F_2\ge g$
and $g-1\in O_{g,F,F_2}$.
\end{proof}

Thus, for $m\le g-2$, either $T_3(S)$ fails to be a numerical semigroup, or
the whole $T_3$-orbit of $S$ consists of numerical semigroups and ends, after
exactly $\#\{s\in S:0<s\le g-2\}$ steps, at $O_{g,F,F_2}$. This parallels the
ordinarization transform, whose orbits end at $\N\setminus\{1,\dots,g\}$,
and the quasi-ordinarization transform, whose orbits end at
$\N\setminus(\{1,\dots,g-1\}\cup\{F\})$, the unique quasi-ordinary
semigroup of genus $g$ and conductor $F+1$
\cite[Section~2.1]{Brasord},
\cite[Lemma~2]{bras-amoros_quasi-ordinarization_2021}. Joining each such $S$
to $T_3(S)$ we obtain a forest whose vertices are the semigroups of genus
$g$ with $m\le g-2$ for which $T_3(S)$ is defined, together with the roots
$O_{g,F,F_2}$, with one tree for each root $O_{g,F,F_2}$
(Proposition~\ref{prop:roots}); most of these trees are trivial
(Proposition~\ref{prop:nontrivial}).
This forest is studied in Section~\ref{sec:forest}.

\subsection{The case \texorpdfstring{$k\ge 4$}{k >= 4}}

If $F<2m$, the orbits of every $T_k$ behave as those of $T_3$.

\begin{corollary}\label{cor:Tkfree}
Let $k\ge 2$ and let $S$ be a numerical semigroup of genus $g$ with
$m\le g-k+1$.
\begin{enumerate}
\item If $F_k>\max\{F/2,\,F-m\}$, then $T_k(S)$ is a numerical semigroup.
\item If $F<2m$, then $T_k^{t}(S)$ is a numerical semigroup for
$0\le t\le r$, where $r=\#\{s\in S:0<s\le g-k+1\}$, and
\[
T_k^{r}(S)=\N\setminus\bigl(\{1,\dots,g-k+1\}\cup A_k(S)\bigr).
\]
\end{enumerate}
\end{corollary}

\begin{proof}
(1) $2F_k>F$, so $2F_k\notin A_k$; and all elements of $A_k\cup\{F_k\}$ lie
in the interval $[F_k,F]$, of length $F-F_k<m$, so no two elements of $A_k$
differ by $m$. Apply Proposition~\ref{prop:Tkkunz}.

(2) Let $S'=T_k(S)$. If $F<2m$, then $F_k>m>\max\{F/2,F-m\}$, so $S'$ is a
numerical semigroup by (1). Its gaps are $(\G(S)\setminus\{F_k\})\cup\{m\}$
with $m<F_k$, so $A_k(S')=A_k(S)$, $F(S')=F$, and $m(S')>m$
(Proposition~\ref{prop:invariants}). Hence $F(S')<2m(S')$, and, as long as
$m(S')\le g-k+1$, we may apply (1) again. By
Proposition~\ref{prop:invariants}(3), each step decreases by one the number
of nonzero elements that are at most $g-k+1$, and the multiplicity is at
most $g-k+1$ exactly while this number is positive. After $r$ steps we
obtain a numerical semigroup of genus $g$ with no nonzero element in
$[1,g-k+1]$ and with $A_k(S)$ among its gaps; these are $g$ gaps, hence all
of them.
\end{proof}

Without the hypothesis $F<2m$, the analogue of Theorem~\ref{thm:iteration}
fails for every $k\ge 4$.

\begin{proposition}\label{prop:noiteration}
For every $k\ge 4$ there is a numerical semigroup $S$ of genus $g$ with
$m\le g-k+1$ such that $S'=T_k(S)$ is a numerical semigroup with
$m(S')\le g-k+1$, but $T_k(S')$ is not a numerical semigroup. One can take
\[
S=\langle 6,7,15,16\rangle,\quad \langle 6,7,16\rangle,\quad
\langle 7,8,18,20\rangle
\]
for $k=4,5,6$, respectively, and
$S=\langle 6,8,2k+9,2k+11,2k+13\rangle$ for $k\ge 7$.
\end{proposition}

\begin{proof}
Let $k\ge 7$ and $S=\langle 6,8,2k+9,2k+11,2k+13\rangle$. Then
$S=\{0,6,8\}\cup\{2n:n\ge 6\}\cup\{2n+1:2n+1\ge 2k+9\}$, so
\[
\G(S)=\{1,2,3,4,5,7,9,10,11\}\cup\{13,15,\dots,2k+7\},
\]
$g=k+7$ and $m=6\le g-k+1=8$. The $k-1$ largest gaps are
$A_k=\{13,15,\dots,2k+7\}\cup\{11\}$, and $F_k=10$. Then
$S'=T_k(S)=\{0,8,10\}\cup\{2n:n\ge 6\}\cup\{2n+1:2n+1\ge 2k+9\}$, which is
closed under addition (all its nonzero even elements are at least $8$ and its
odd elements are at least $2k+9$), and $m(S')=8\le g-k+1$. The $k$-th largest
gap of $S'$ is $9$, so $T_k(S')=(S'\setminus\{8\})\cup\{9\}$ contains $9$
and the even number $2k-2\ge 12$, but not $9+(2k-2)=2k+7=F$.

For $k=4$, $S=\langle 6,7,15,16\rangle$ has
$\G(S)=\{1,2,3,4,5,8,9,10,11,17\}$, $g=10$, $A_4=\{17,11,10\}$ and
$F_4=9$. Here $2F_4=18\notin A_4$, and the only $j$ with $F_j-6\in A_4$ is
$j=1$, with $F_1-F_4=8=1\cdot 6+2$ and $w_2=14$, so $\kappa_2=2>1$. By
Proposition~\ref{prop:Tkkunz}, $S'=T_4(S)=\{0,7,9,12,13,14,15,16,18,\to\}$
is a numerical semigroup, with $m(S')=7=g-k+1$. Its fourth largest gap is
$8$, and $F-8=9\in S'\setminus\{7\}$, so $T_4(S')$ is not a numerical
semigroup by Theorem~\ref{thm:Tk}.

The cases $k=5,6$ are checked in the same way. For $k=5$,
$S=\langle 6,7,16\rangle$ has $\G(S)=\{1,\dots,5,8,9,10,11,15,17\}$,
$g=11$, $A_5=\{17,15,11,10\}$ and $F_5=9$; then $S'=T_5(S)$ has
$m(S')=7=g-k+1$, its fifth largest gap is $8$, and $F-8=9\in S'\setminus\{7\}$.
For $k=6$, $S=\langle 7,8,18,20\rangle$ has
$\G(S)=\{1,\dots,6,9,10,11,12,13,17,19\}$, $g=13$ and $F_6=10$; then
$S'=T_6(S)$ has $m(S')=8=g-k+1$, its sixth largest gap is $9$, and
$F-9=10\in S'\setminus\{8\}$. In both cases $T_k(S')$ is not a numerical
semigroup by Theorem~\ref{thm:Tk}, while $S'$ is one by
Proposition~\ref{prop:Tkkunz} (we also checked these two cases by computer).
\end{proof}

The semigroup $S=\langle 6,7,15,16\rangle$ also shows that the conditions
for different $k$ are independent: $T_4(S)$ is a numerical semigroup, but
$T_3(S)$ is not, since $F-F_2=6=m$ and $F-F_3=7\in S$. More precisely, an
exhaustive computation shows that for all $3\le k'<k\le 6$ each of the four
combinations (defined or not) for $T_{k'}(S)$ and $T_k(S)$ occurs among the
semigroups of genus at most $16$ with $m\le g-k+1$.

\begin{remark}\label{rem:R}
The transforms $T_k$ with $k\ge 2$ can fail because the gap that is added,
$F_k$, need not be a special gap of $S\setminus\{m\}$. Adding $F$ instead is
always possible: if $x<F$ is a minimal generator of $S$, then
$S\setminus\{x\}$ is a numerical semigroup~\cite[Exercise~2.1]{RoGar09},
and $F\in\SG(S\setminus\{x\})$: for $s\in S\setminus\{x\}$ with $s>0$ we have
$F+s>F>x$, so $F+s\in S\setminus\{x\}$, and likewise $2F\in S\setminus\{x\}$; so $(S\setminus\{x\})\cup\{F\}$ is a numerical
semigroup of genus $g$ by~\cite[Proposition~4.33]{RoGar09}. This suggests
the following variant, which keeps the multiplicity fixed. If $S$ has a
minimal generator in the open interval $(m,F)$, let $x$ be the largest one
and put $R(S)=(S\setminus\{x\})\cup\{F\}$. Then:
\begin{enumerate}
\item $R(S)$ is a numerical semigroup of genus $g$ and multiplicity $m$, and
$F(R(S))=\max\{F_2,x\}<F$, so the iteration of $R$ terminates.
\item $R$ is not defined at $S$ if and only if $S\cap[0,F]\subseteq m\N$.
(The smallest element of $S\cap(0,F)$ that is not a multiple of $m$ is a
minimal generator.)
\item For $2\le m\le g+1$ there is exactly one such terminal semigroup of
genus $g$ and multiplicity $m$: writing $g=q(m-1)+r$ with $1\le r\le m-1$,
it is
\[
O_{g,m}=\{0,m,2m,\dots,qm\}\cup\{n\in\N:n\ge qm+r+1\}.
\]
Indeed, if $S\cap[0,F]\subseteq m\N$ and $F=qm+r$ with $0<r<m$, then
$S\cap[0,F]=\{0,m,\dots,qm\}$ and $g=F+1-(q+1)=q(m-1)+r$, and this
decomposition of $g$ is unique.
\item In Kunz coordinates $R$ moves one unit from the coordinate of the
Frobenius number to that of the removed generator: if $F\equiv j$ and
$x\equiv i\pmod m$, then $i\ne j$ (otherwise $F\in x+m\N\subseteq S$), and
$R(S)$ has $\kappa_i+1$ and $\kappa_j-1$ in places $i$ and $j$, the other
coordinates being unchanged. Indeed $x=w_i$, since a minimal generator other
than $m$ lies in $\Ap(S,m)$; removing it makes $x+m$ the element of residue
$i$, and adding $F=w_j-m$~\cite[Proposition~2.12]{RoGar09} makes $F$ the
element of residue $j$. The Kunz vector of the root $O_{g,m}$ is as
balanced as possible: $\kappa_i=q+1$ for $1\le i\le r$ and $\kappa_i=q$ for $r<i\le m-1$. We
also checked this description of $R$ by computer for $g\le 20$ and $m\le 8$.
\end{enumerate}
Hence, joining each $S$ to $R(S)$, the numerical semigroups of genus $g$
form $g$ trees, one for each multiplicity $m=2,\dots,g+1$, with roots
$O_{g,m}$; for $m=g+1$ the root is the ordinary semigroup and for $m=2$ the
tree consists of $\langle 2,2g+1\rangle$ alone. By computation, the
numbers of semigroups at each depth, summed over $m$, are nondecreasing in
$g$ for $g\le 25$, as in~\cite[Conjecture~7]{Brasord}, but for fixed $m$
this fails: for $m=5$ there are $10$ semigroups of genus $10$ at depth $2$
and only $9$ of genus $11$. We have not found the transform $R$ in the
literature.
\end{remark}

\section{The \texorpdfstring{$T_3$}{T3}-forest}\label{sec:forest}

\begin{figure}[ht]
\centering
\begin{tikzpicture}[
  every node/.style={draw,rounded corners=2pt,inner sep=3pt,font=\small},
  level distance=13mm, sibling distance=40mm, grow=down,
  edge from parent/.style={draw,<-,thick}]
\node {$O_{10,17,15}=\langle 9,10,11,12,13,14,16\rangle$}
  child {node {$\langle 8,10,11,12,13,14\rangle$}
    child {node {$\langle 6,8,10,13\rangle$}
      child {node {$S^*=\langle 4,6,19,21\rangle$}}}}
  child {node {$\langle 7,9,11,12,13\rangle$}};
\end{tikzpicture}
\caption{The tree of the $T_3$-forest of genus $10$ rooted at
$O_{10,17,15}=\N\setminus(\{1,\dots,8\}\cup\{15,17\})$. Each arrow goes
from $S$ to $T_3(S)$, and the depth of a node is its distance to the root.
All five semigroups have $F=17$ and $F_2=15$. The semigroup
$S^*=\langle 4,6,19,21\rangle$ has depth $3=\lfloor g/2\rfloor-2$, the
maximum for $g=10$ (Theorem~\ref{thm:maxdepth} and the remark after it).}
\label{fig:tree}
\end{figure}
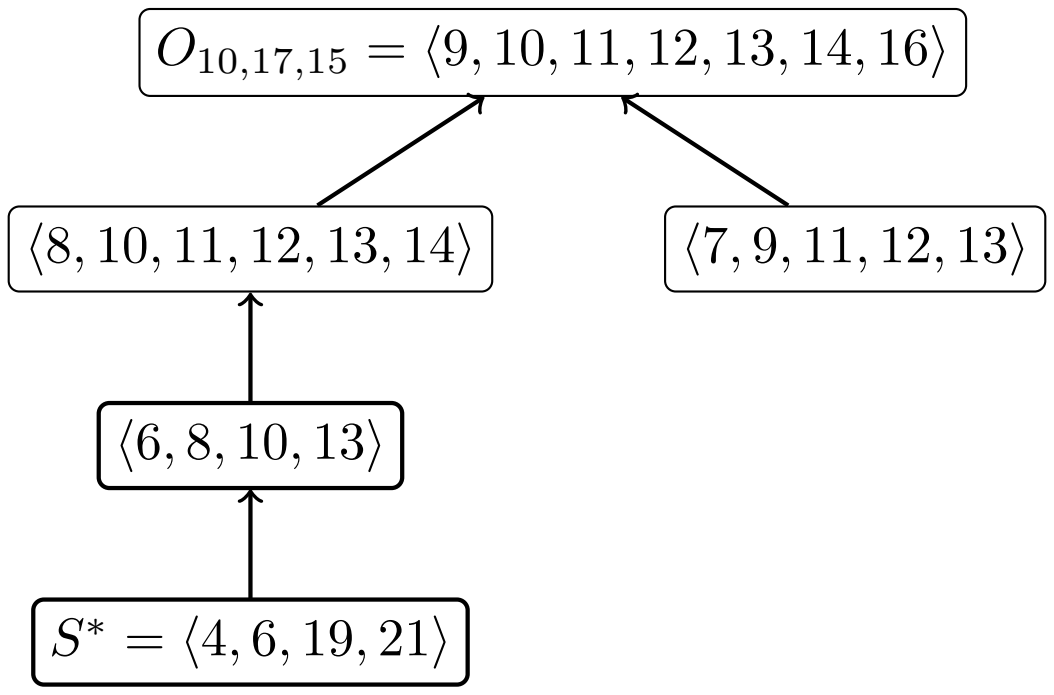

Throughout this section $g\ge 3$. For a numerical semigroup $S$ of genus
$g$ with $m\le g-2$ for which $T_3(S)$ is a numerical semigroup, we call
\[
r(S)=\#\{s\in S:0<s\le g-2\}
\]
the \emph{depth} of $S$; by Corollary~\ref{cor:chain} it is the number of
steps needed to reach $O_{g,F,F_2}$. By \cite[Lemma~1]{Brasord},
$r(S)$ equals the ordinarization number of $S$ minus
$\#(S\cap\{g-1,g\})$. Figure~\ref{fig:tree} shows one tree of the forest
of genus $10$, computed directly.

\begin{proposition}\label{prop:roots}
A numerical semigroup $S$ of genus $g$ satisfies $m\ge g-1$ if and only if
$S=O_{g,F,F_2}$ for some $F>F_2>g-2$. The set $O_{g,F,F_2}$ is a numerical
semigroup if and only if either $F_2=g-1$ and $g\le F\le 2g-1$, or
$g\le F_2<F\le 2g-3$, or $(F,F_2)=(2g-1,g)$. In particular there are
exactly $(g^2-3g+8)/2$ numerical semigroups of genus $g$ with $m\ge g-1$.
\end{proposition}

\begin{proof}
If $m\ge g-1$, then $\{1,\dots,g-2\}\subseteq\G(S)$ and the remaining two
gaps are $F$ and $F_2$, so $S=O_{g,F,F_2}$; the converse is clear.
If $F_2=g-1$, then $O_{g,F,g-1}=\{0\}\cup\{n\ge g:n\neq F\}$, which is a
numerical semigroup if and only if $F\le 2g-1$. If $F_2\ge g$, the nonzero
elements of $O=O_{g,F,F_2}$ are at least $g-1$, so a sum of two of them is at
least $2g-2$. Hence $O$ is closed under addition if and only if neither $F_2$
nor $F$ is of the form $x+y$ with $x,y\in O\setminus\{0\}$. Since
$F\le 2g-1$ (see \cite[Lemma~2.14]{RoGar09}), only $2g-2$ and $2g-1$ can be
such sums. As $g-1\in O$, the integer $2g-2=(g-1)+(g-1)$ cannot be a gap, and
the only decomposition $2g-1=(g-1)+g$ with summands at least $g-1$ shows that
$2g-1$ can be a gap only if $g$ is a gap, that is, $F_2=g$, $F=2g-1$.
This gives the three families. Counting, we obtain
$g+\binom{g-2}{2}+1=(g^2-3g+8)/2$.
\end{proof}

Thus the roots of the $T_3$-forest are exactly the semigroups with
$m\ge g-1$, and
\begin{equation}\label{eq:decomposition}
n_g=\frac{g^2-3g+8}{2}+E_g+\sum_{r\ge 1}t_{g,r},
\end{equation}
where $t_{g,r}$ is the number of semigroups of genus $g$ and depth $r$, and
$E_g$ is the number of semigroups of genus $g$ with $m\le g-2$ for which
$T_3(S)$ is not a numerical semigroup.

\begin{proposition}\label{prop:irreducible}
Let $S$ be an irreducible numerical semigroup of genus $g$ with
$m\le g-2$. Then $T_3(S)$ is not a numerical semigroup.
\end{proposition}

\begin{proof}
We use the characterizations of \cite[Proposition~4.4 and
Corollary~4.5]{RoGar09}. Let $x\in(F-m,F)$ be a gap. Then $0<F-x<m$, so
$F-x\notin S$. This is impossible if $S$ is symmetric, and if $S$ is
pseudo-symmetric it forces $x=F/2$; but then $F=2g-2$ and
$F-m\ge g>F/2$, so $F/2\notin(F-m,F)$. Hence $(F-m,F)$ contains no gaps, and
since $F-m$ is a gap (Lemma~\ref{lem:basic}(2)), $F_2=F-m$. If $2F_3=F$,
condition (1) of Theorem~\ref{thm:T3} fails. Otherwise $F-F_3\in S$ by
irreducibility, and $F-F_3>F-F_2=m$, so $T_3(S)$ is not a numerical
semigroup by the last statement of Theorem~\ref{thm:T3}.
\end{proof}

\begin{proposition}\label{prop:nontrivial}
Let $g\ge 9$. The tree rooted at $O_{g,F,F_2}$ contains a semigroup other
than its root if and only if $g\le F_2<F\le 2g-3$ and
$(F,F_2)\neq(2g-3,2g-4)$. Consequently there are exactly $(g-1)(g-4)/2$
such trees.
\end{proposition}

\begin{proof}
A child of $O=O_{g,F,F_2}$ is a semigroup $S$ of depth $1$ with
$T_3(S)=O$, that is,
$S=\N\setminus\bigl((\{1,\dots,g-2\}\setminus\{m\})\cup\{x,F_2,F\}\bigr)$
with $m\le g-2<x<F_2$, such that $S$ is a numerical semigroup (then
$T_3(S)=O$ is one as well).

If $F_2=g-1$ there is no room for $x$. If $(F,F_2)=(2g-1,g)$, then $S$
would be symmetric by \cite[Corollary~4.5]{RoGar09}, and
Proposition~\ref{prop:irreducible} applies. If $(F,F_2)=(2g-3,2g-4)$,
then $m\neq g-2$ because $2(g-2)=F_2$; for $m\le g-3$ the integers
$2g-4-m$ and $2g-3-m$ lie in $[g-1,2g-5]$, and both must be gaps of $S$,
since adding $m$ to them gives $F_2$ and $F$; but $x$ is the only gap of
$S$ in that interval.

Now let $g\le F_2<F\le 2g-3$, $(F,F_2)\neq(2g-3,2g-4)$. We exhibit a child.
\begin{itemize}
\item If $2g-4\notin\{F_2,F\}$, take $m=g-2$ and $x=g-1$. The nonzero
elements of $S$ are $g-2$ and the integers $n\ge g$ other than $F_2,F$;
all sums of two of them are $2g-4$ or at least $2g-2>F$, so $S$ is a numerical
semigroup.
\item If $F=2g-4$ and $F_2\neq 2g-6$, take $m=g-3$ and $x=g-1$. The sums of
two nonzero elements are $2g-6$ (not a gap, since $2g-6\ge g$ and
$2g-6\neq F_2,F$) or larger than $F$: indeed $3(g-3)>2g-4$, and every other
sum is at least $(g-3)+g=2g-3$.
\item If $(F,F_2)=(2g-4,2g-6)$, take $m=g-4$ and $x=g$. The nonzero elements
of $S$ up to $F$ are $g-4$, $g-1$ and the integers in $[g+1,2g-5]$ other
than $2g-6$. Sums involving $g-4$ are $2g-8$, which lies in $[g+1,2g-7]$ and so in
$S$ (here $g\ge 9$ is used), $(g-4)+(g-1)=2g-5\in S$, and values larger than
$F$ (note $3(g-4)>2g-4$); sums of two elements $\ge g-1$ are at least $2g-2>F$. So $S$ is a
numerical semigroup.
\end{itemize}
The count is $\binom{g-2}{2}-1=(g-1)(g-4)/2$.
\end{proof}

\begin{theorem}\label{thm:maxdepth}
Let $g\ge 12$. The maximum depth of a semigroup of genus $g$ in the
$T_3$-forest is $\lfloor g/2\rfloor-2$, and the only semigroup attaining it is
\[
S^*=\langle 4,6,2g-1,2g+1\rangle=\{0,4,6,8,\dots\}\cup\{n\ge 2g-1\}.
\]
\end{theorem}

\begin{proof}
First, $S^*$ has gaps $2$ and the $g-1$ odd integers $1,3,\dots,2g-3$, so it
has genus $g$, $m=4\le g-2$, $F=2g-3$, $F_2=2g-5$, $F_3=2g-7$. Since $2F_3$ is
even and $F-F_2=2\neq m$, $T_3(S^*)$ is a numerical semigroup by
Theorem~\ref{thm:T3}, and $r(S^*)$ is the number of even integers in
$[4,g-2]$, namely $\lfloor g/2\rfloor-2$.

Now let $S$ be in the forest, with ordinarization number $o$, so that
$r(S)=o-\#(S\cap\{g-1,g\})$. By \cite[Lemmas~2 and~4]{Brasord},
$o\le\lfloor g/2\rfloor$, with equality only for $\langle 2,2g+1\rangle$,
for which $T_3$ fails (it is symmetric). Suppose $o=\lfloor g/2\rfloor-1$,
and note that $o\ge(g+2)/3$ when $g\ge 10$ is even or $g\ge 13$ is odd.
By \cite[Theorem~13]{Brasord} with $\omega=1$, $S$ is built from
$\Omega=\N\setminus\{1\}$ and an $\Omega$-closed set $B\ni 0$ of size $2$,
that is, $B=\{0,1\}$ or $B=\{0,2\}$; this gives $S^*$ and
$\{0,4,6,8,\dots\}\cup\{2g-3,2g+1\}\cup\{n\ge 2g\}$, which is symmetric
(its Frobenius number is $2g-1$). Both contain the even integer of
$\{g-1,g\}$, so $r(S)\le o-1=\lfloor g/2\rfloor-2$, with equality only for
$S=S^*$ (Proposition~\ref{prop:irreducible} excludes the other one).

It remains to exclude $o=r(S)=\lfloor g/2\rfloor-2$ with
$S\cap\{g-1,g\}=\emptyset$. If $g\ge 16$ is even or $g\ge 19$ is odd, then
$o\ge(g+2)/3$ and, by \cite[Lemma~11]{Brasord}, all nonzero elements of $S$
that are at most $g$ are even. As $2\notin S$ (otherwise $S=\langle 2,2g+1\rangle$, whose
ordinarization number is $\lfloor g/2\rfloor$), they lie among the
$\lfloor g/2\rfloor-2$ even integers of $[4,g-2]$, so they are all of them.
Then $4$ and $g-4$ (if $g$ is even) or $4$ and $g-5$ (if $g$ is odd) are in
$S$, and so $g\in S$ or $g-1\in S$, a contradiction. For $12\le g\le 18$
the statement was checked by exhaustive computation.
\end{proof}

By direct computation, for $g=11$ there are five semigroups at the maximum
depth $3$, and for $g=10$ the statement of Theorem~\ref{thm:maxdepth} also
holds.

\begin{remark}\label{rem:forestdata}
We computed $t_{g,r}$ and $E_g$ for all $g\le 32$ by traversing the tree of
numerical semigroups and checking directly whether each $T_3(S)$ is closed
under addition; the totals agree with the known values of
$n_g$~\cite{FrHi16}, as
required by~\eqref{eq:decomposition}. In this range $t_{g,r}\le t_{g+1,r}$
for all $r$ and $E_g\le E_{g+1}$. If both inequalities held for every $g$,
\eqref{eq:decomposition} would give $n_g\le n_{g+1}$; the first one is the
analogue for the $T_3$-forest of \cite[Conjecture~7]{Brasord} and of the
corresponding conjecture for the quasi-ordinarization forest
\cite{bras-amoros_quasi-ordinarization_2021}. Unlike those forests, the
$T_3$-forest has about $g^2/2$ trees whose sizes show no apparent
regularity, so we do not expect it to give a simpler route to the
monotonicity of $n_g$.
\end{remark}

\section{Density}\label{sec:density}

Although the iteration of $T_k$ can break down for $k\ge 4$
(Proposition~\ref{prop:noiteration}), the obstructions to a single
application of $T_k$ are rare, uniformly in $k$ up to a fixed fraction of the
genus. We use the
following results of Kaplan and Ye. Let
$\gamma=(5+\sqrt5)/10\approx 0.7236$. For every fixed $\varepsilon>0$, the
proportion of numerical semigroups of genus $g$ satisfying
$(2-\varepsilon)m<F<(2+\varepsilon)m$ tends to $1$
\cite[Theorem~4]{KaYe13}, and so does the proportion of those satisfying
$(\gamma-\varepsilon)g<m<(\gamma+\varepsilon)g$
\cite[Proposition~16]{KaYe13}.

\begin{theorem}\label{thm:densityk}
Let $0<\delta<1-\gamma=(5-\sqrt5)/10$. Then the proportion of numerical
semigroups $S$ of genus $g$ such that $m\le g-\lfloor\delta g\rfloor+1$ and
$T_k(S)$ is a numerical semigroup for every $1\le k\le\delta g$ tends to $1$
as $g\to\infty$. In particular, for each fixed $k$, $T_k(S)$ is a numerical
semigroup for asymptotically almost all numerical semigroups $S$.
\end{theorem}

\begin{proof}
Choose $\varepsilon>0$ with $(1+\varepsilon)(\gamma+\varepsilon)<1-\delta$. By
the results of Kaplan and Ye, almost all numerical semigroups of genus $g$
satisfy $F<(2+\varepsilon)m$ and $m<(\gamma+\varepsilon)g$. Let $S$ be one of
them and $1\le k\le\delta g$. Then $m<(\gamma+\varepsilon)g<(1-\delta)g\le
g-k$, so $m\le g-k+1$ (in particular $m\le g-\lfloor\delta g\rfloor+1$)
and $F_k>m$ by Lemma~\ref{lem:basic}(4).

Suppose that $T_k(S)$ is not a numerical semigroup. By
Proposition~\ref{prop:Tkkunz}, either (A) $2F_k\in A_k$, or (B) there are
$j<i<k$ with $F_j-m=F_i$. In both cases we count the gaps of $S$: they lie in
$\{1,\dots,m-1\}$, in the open interval $(m,F_k)$, or in
$\{F_1,\dots,F_k\}$, so
\[
g\le (m-1)+\max\{0,F_k-m\}+k .
\]
In case (A), $F_k\le F/2<(1+\varepsilon/2)m$. In case (B),
$F_k<F_i=F_j-m\le F-m<(1+\varepsilon)m$. In both cases
$g<(1+\varepsilon)m+k\le(1+\varepsilon)m+\delta g$, so
\[
(1-\delta)g<(1+\varepsilon)m<(1+\varepsilon)(\gamma+\varepsilon)g<(1-\delta)g,
\]
a contradiction. Hence $T_k(S)$ is a numerical semigroup for every
$k\le\delta g$.
\end{proof}

The bound on $\delta$ is optimal for this statement. If $\delta>1-\gamma$,
take $0<\varepsilon<(\delta-1+\gamma)/2$; by~\cite[Proposition~16]{KaYe13},
almost all numerical semigroups of genus $g$ satisfy
$m>(\gamma-\varepsilon)g$; since $\gamma-\varepsilon>1-\delta+\varepsilon$, for
$g>2/\varepsilon$ this gives $m>(1-\delta)g+2\ge g-\lfloor\delta g\rfloor+1$. So the proportion in
Theorem~\ref{thm:densityk} tends to $0$: for $k$ close to $\delta g$ the
semigroup is not even in the natural domain of $T_k$.

For $k=3$ the same argument gives a slightly stronger statement, which
isolates the only obstruction that is not rare for elementary reasons.

\begin{corollary}\label{cor:density3}
The proportion of numerical semigroups of genus $g$ with $F-F_2=m$ tends to
$0$ as $g\to\infty$. Consequently, the proportion of numerical semigroups $S$
of genus $g$ for which $T_3(S)$ is a numerical semigroup tends to $1$.
\end{corollary}

\begin{proof}
Let $S$ have genus $g$ and $F-F_2=m$. Then no integer in $(F-m,F)$ is a
gap, so every gap of $S$ lies in $\{1,\dots,m-1\}$, in the open interval
$(m,F-m)$, or in $\{F-m,F\}$. Hence
\[
g\le (m-1)+\max\{0,F-2m-1\}+2 .
\]
If moreover $F<(2+1/3)m$, then $g<(4/3)m+1$. If also
$m<(\gamma+1/50)g$, then $m<0.744\,g$, so $g<0.992\,g+1$, which is
impossible for $g\ge 125$. Therefore, for $g\ge 125$, every semigroup of
genus $g$ with $F-F_2=m$ has $F\ge(2+1/3)m$ or $m\ge(\gamma+1/50)g$, and
both sets have density $0$ by the results of Kaplan and Ye
(with $\varepsilon=1/3$ and $\varepsilon=1/50$, respectively). The second statement is the case $k=3$ of
Theorem~\ref{thm:densityk}.
\end{proof}

\begin{remark}\label{rem:data}
Two quantitative observations complete the picture for $k=3$.
\begin{enumerate}
\item The failures of type (A), $2F_3\in\{F_2,F\}$, are few: if
$2F_3\le F$, then the only possible element of $S$ in $(0,F/2)$ is $F-F_2$
(for $s\in S\cap(0,F/2)$, $F-s$ is a gap in $(F/2,F)$, hence equal to $F_2$),
so $\lceil F/2\rceil-2\le g\le\lceil F/2\rceil+2$ and $S$ is determined by
$F$, $F_2$, and whether $F-F_2$ and $F/2$ belong to $S$. Hence there are
$O(g)$ such semigroups of genus $g$, a vanishing proportion since $n_g$ grows
exponentially~\cite{Zhai2013}. In the computed range $20\le g\le 27$ there
are only $27,28,29,31,33,33,36,37$ of them among all numerical semigroups of
genus $g$, consistent with this bound.
\item The convergence in Corollary~\ref{cor:density3} is slow. By
exhaustive computation over all numerical semigroups of genus $g\le 29$ (the
totals agree with the known values of $n_g$~\cite{FrHi16}), the proportion of $S$ for which
$T_3(S)$ is not a numerical semigroup is $2.56\%$ for $g=20$, $1.29\%$ for
$g=25$ and $0.72\%$ for $g=29$; the proportion with $F-F_2=m$ is $5.8\%$
for $g=20$ and $3.3\%$ for $g=25$. Table~\ref{tab:datak} shows the
corresponding proportions for $3\le k\le 6$. The semigroups with
$F-F_2=m$ are exactly the semigroups obtained from a semigroup $P$ of genus
$g-1$ by removing $F(P)+m(P)$, when this is a minimal generator of $P$
(cf.~\cite[Proposition~7.1]{RoGar09}).
\end{enumerate}
\end{remark}

\begin{table}[ht]
\centering
\small
\begin{tabular}{rrrrrr}
\toprule
$g$ & $n_g$ & $k=3$ & $k=4$ & $k=5$ & $k=6$\\
\midrule
12 & 592 & 0.118 & 0.323 & 0.573 & 0.728\\
16 & 4806 & 0.052 & 0.156 & 0.338 & 0.542\\
20 & 37396 & 0.026 & 0.081 & 0.183 & 0.342\\
24 & 282828 & 0.015 & 0.046 & 0.104 & 0.201\\ 
\bottomrule
\end{tabular}
\vspace{5pt}
\caption{Proportion of numerical semigroups of genus $g$ for which $T_k(S)$
is not a numerical semigroup (computed exhaustively over all semigroups of
genus $g$, including those outside the natural domain).}
\label{tab:datak}
\end{table}

\section{Open questions}\label{sec:questions}

\begin{question}
Is $t_{g,r}\le t_{g+1,r}$ for all $g$ and $r$ (Remark~\ref{rem:forestdata})?
Do the numbers $t_{g,\lfloor g/2\rfloor-2-j}$ stabilize for fixed $j$, as
the corresponding ordinarization numbers do~\cite[Theorem~13]{Brasord}?
\end{question}

\begin{question}
For $k\ge 4$, describe the numerical semigroups $S$ (with $m\le g-k+1$)
whose whole $T_k$-orbit consists of numerical semigroups, and hence ends at
$\N\setminus(\{1,\dots,g-k+1\}\cup A_k(S))$. Is the number of failures of
type (A) polynomial in $g$ for each fixed $k$, as it is for $k=3$
(Remark~\ref{rem:data})?
\end{question}

\begin{question}
What is the rate of convergence in Corollary~\ref{cor:density3} and in
Theorem~\ref{thm:densityk}?
\end{question}

\section*{Declarations}

\subsection*{Funding}
The author received no specific
funding for this work.

\subsection*{Conflict of interest}
The author has no competing interests to declare that are relevant to the
content of this article.

\subsection*{Data availability}
No external datasets were used. All the data reported in the paper (the
counts in Remarks~\ref{rem:forestdata} and~\ref{rem:data} and in
Table~\ref{tab:datak}) were generated with the code described below and
can be reproduced with it.

\subsection*{Code availability}
The programs used to verify the results (Python, C and GAP), written with the
assistance of Claude (Anthropic), are available on GitHub at
\begin{center}
\url{https://github.com/Fermat66/third-gap-numerical-semigroups}
\end{center}
and are archived at Zenodo,
\href{https://doi.org/10.5281/zenodo.25208772}{doi:10.5281/zenodo.25208772}.

\subsection*{AI use declaration}
Generative AI (Claude Opus 5.5 and Claude Sonnet 5.5, Anthropic) was used in
the research and in the preparation of this manuscript, as described in the
paragraph ``Methodology and use of AI tools'' in Section~1. The author
posed the problem, reviewed and verified all AI-assisted content and is
solely responsible for the article.

\bibliographystyle{amsplain-nodash}
\bibliography{references}

\providecommand{\bysame}{\leavevmode\hbox to3em{\hrulefill}\thinspace}
\providecommand{\MR}{\relax\ifhmode\unskip\space\fi MR }
\providecommand{\MRhref}[2]{%
  \href{http://www.ams.org/mathscinet-getitem?mr=#1}{#2}
}
\providecommand{\href}[2]{#2}
\begin{thebibliography}{10}

\bibitem{AsGa16}
A.~Assi and P.~A. Garc{\'i}a-S{\'a}nchez, \emph{Numerical semigroups and
  applications}, RSME Springer Series, vol.~1, Springer, Cham, 2016.

\bibitem{BlRo12}
V.~Blanco and J.~C. Rosales, \emph{The set of numerical semigroups of a given
  genus}, Semigroup Forum \textbf{85} (2012), no.~2, 255--267.

\bibitem{Brasfib}
M.~Bras-Amor{\'o}s, \emph{Fibonacci-like behavior of the number of numerical
  semigroups of a given genus}, Semigroup Forum \textbf{76} (2008), no.~2,
  379--384.

\bibitem{Brasord}
M.~Bras-Amor{\'o}s, \emph{The ordinarization transform of a numerical semigroup
  and semigroups with a large number of intervals}, Journal of Pure and Applied
  Algebra \textbf{216} (2012), no.~11, 2507--2518.

\bibitem{bras-amoros_quasi-ordinarization_2021}
M.~Bras-Amor{\'o}s, H.~P{\'e}rez-Ros{\'e}s, and J.~M. Serradilla-Merinero,
  \emph{Quasi-ordinarization transform of a numerical semigroup}, Symmetry
  \textbf{13} (2021), no.~6, 1084.

\bibitem{Cyr26}
S.~Cyrusian and N.~Kaplan, \emph{Ordinarization numbers of numerical
  semigroups}, Communications in Algebra \textbf{55} (2027), no.~1, 84--107.

\bibitem{ElFr20}
S.~Eliahou and J.~Fromentin, \emph{Gapsets and numerical semigroups}, Journal
  of Combinatorial Theory, Series A \textbf{169} (2020), 105129.

\bibitem{FrHi16}
J.~Fromentin and F.~Hivert, \emph{Exploring the tree of numerical semigroups},
  Mathematics of Computation \textbf{85} (2016), no.~301, 2553--2568.

\bibitem{Kap17}
N.~Kaplan, \emph{Counting numerical semigroups}, The American Mathematical
  Monthly \textbf{124} (2017), no.~9, 862--875.

\bibitem{KaYe13}
N.~Kaplan and L.~Ye, \emph{The proportion of {W}eierstrass semigroups}, Journal
  of Algebra \textbf{373} (2013), 377--391.

\bibitem{Kunz87}
E.~Kunz, \emph{{\"U}ber die {K}lassifikation {numerischer} {H}albgruppen},
  Regensburger Mathematische Schriften, vol.~11, Fakult{\"a}t f{\"u}r
  Mathematik der Universit{\"a}t Regensburg, Regensburg, 1987.

\bibitem{Liu26}
M.~Liu, \emph{Genus monotonicity for numerical semigroups}, Preprint,
  arXiv:2611.38230v3, 2026.

\bibitem{MoRo22}
M.~A. Moreno-Fr{\'i}as and J.~C. Rosales, \emph{Counting the numerical
  semigroups with a specific special gap}, Communications in Algebra
  \textbf{50} (2022), no.~12, 5132--5144.

\bibitem{RoGar09}
J.~C. Rosales and P.~A. Garc{\'i}a-S{\'a}nchez, \emph{Numerical semigroups},
  Developments in Mathematics, vol.~20, Springer, New York, 2009.

\bibitem{RGGB02}
J.~C. Rosales, P.~A. Garc{\'i}a-S{\'a}nchez, J.~I. Garc{\'i}a-Garc{\'i}a, and
  M.~B. Branco, \emph{Systems of inequalities and numerical semigroups},
  Journal of the London Mathematical Society (2) \textbf{65} (2002), no.~3,
  611--623.

\bibitem{Zhai2013}
A.~Zhai, \emph{Fibonacci-like growth of numerical semigroups of a given genus},
  Semigroup Forum \textbf{86} (2013), no.~3, 634--662.

\end{thebibliography}

\end{document}